\documentclass[11pt,a4paper]{article}
\usepackage{fontspec}
\usepackage{amsmath,amssymb,amsthm}
\usepackage[a4paper,left=28mm,right=28mm,top=25mm,bottom=25mm]{geometry}
\usepackage{microtype}
\usepackage{hyperref}
\hypersetup{hidelinks}
\newcommand{\supp}{\operatorname{supp}}
\newcommand{\one}{\mathbf1}
\DeclareMathOperator{\RT}{RT}
\newtheorem{theorem}{Theorem}[section]
\newtheorem{lemma}[theorem]{Lemma}
\newtheorem{proposition}[theorem]{Proposition}
\newtheorem{corollary}[theorem]{Corollary}
\newtheorem{claim}{Claim}
\newtheorem{conjecture}[theorem]{Conjecture}
\theoremstyle{definition}
\newtheorem{definition}[theorem]{Definition}
\theoremstyle{remark}
\newtheorem*{remark}{Remark}
\usepackage{framed}
\newtheoremstyle{compactalgorithm}{0pt}{0pt}{\normalfont}{}{\bfseries}{.}{0.5em}{}
\theoremstyle{compactalgorithm}
\newtheorem{algorithm}{Algorithm}[section]
\theoremstyle{remark}
\newenvironment{algorithmframe}{%
  \par\noindent\begin{minipage}{\linewidth}%
  \setlength{\FrameSep}{8pt}%
  \setlength{\OuterFrameSep}{6pt}%
  \begin{framed}%
  \linespread{1}\selectfont
  \setlength{\parindent}{0pt}%
  \setlength{\parskip}{2pt}%
  \setlength{\abovedisplayskip}{4pt}%
  \setlength{\belowdisplayskip}{4pt}%
  \setlength{\abovedisplayshortskip}{3pt}%
  \setlength{\belowdisplayshortskip}{3pt}%
}{\end{framed}\end{minipage}\par}
\hypersetup{
  pdftitle={Clique factors in dense graphs without large Kℓ-free sets},
  pdfauthor={Xinmin Hou, Xiangyang Wang, Zhi Yin}}
\title{Clique factors in dense graphs\\without large $K_\ell$-free sets%
\thanks{\raggedright This work was supported by the National Key Research and Development Program of China (2023YFA1010203), the National Natural Science Foundation of China (No.~12471336), and the Innovation Program for Quantum Science and Technology (2021ZD0302902).}}
\author{Xinmin Hou$^{a,b}$ \quad Xiangyang Wang$^{a}$ \quad Zhi Yin$^{a}$\\[2mm]
\small $^{a}$School of Mathematical Sciences,\\
\small University of Science and Technology of China, Hefei 230026, Anhui, China\\
\small $^{b}$Hefei National Laboratory,\\
\small University of Science and Technology of China, Hefei 230088, Anhui, China\\[1mm]
\small \href{mailto:xmhou@ustc.edu.cn}{\texttt{xmhou@ustc.edu.cn}} (X.~Hou),\quad
\href{mailto:wangxiangyang@mail.ustc.edu.cn}{\texttt{wangxiangyang@mail.ustc.edu.cn}} (X.~Wang),\\
\small \href{mailto:yinzhi@mail.ustc.edu.cn}{\texttt{yinzhi@mail.ustc.edu.cn}} (Z.~Yin)}
\date{19 November 2026}
\begin{document}
\newcommand{\containsno}{\text{ contains no }}
\maketitle
\begin{abstract}
For a graph $G$, let $\alpha_\ell(G)$ be the largest size of a vertex set inducing no $K_\ell$.
We prove that, for every pair of integers $r>\ell\ge2$ and every $\mu>0$, there are $\alpha>0$ and $n_0$ such that every $n$-vertex graph $G$ with $n\ge n_0$, $r\mid n$, $\alpha_\ell(G)\le\alpha n$, and
$$
 \delta(G)\ge\left(\max\left\{1-\frac\ell r,
 \frac1{2-\rho_\ell(r-1)}\right\}+\mu\right)n
$$
has a $K_r$-factor. Here $\rho_\ell(r-1)$ is the Ramsey--Tur\'an density, with value $0$ by convention when $r=\ell+1$.
This gives an affirmative answer to a question of Han, Hu, Wang and Yang. Together with known lower bounds, it determines the asymptotic minimum degree threshold sought by Nenadov and Pehova.
In particular, $\alpha_3(G)=o(n)$ and $\delta(G)\ge(6/11+\mu)n$ force a $K_6$-factor for sufficiently large $n\in6\mathbb N$.

\end{abstract}

\section{Introduction}\label{sec:introduction}

A $K_r$-tiling in a graph is a collection of vertex-disjoint copies of $K_r$. It is a $K_r$-factor if it covers every vertex. The Hajnal--Szemer\'edi theorem~\cite{HS} states that every $n$-vertex graph with $r\mid n$ and minimum degree at least $(1-1/r)n$ has a $K_r$-factor. Its extremal obstruction contains a large independent set. This leads to the Ramsey--Tur\'an question of how much the degree condition can be weakened when large sparse vertex sets are excluded.

For an integer $\ell\ge2$, define
$$
 \alpha_\ell(G)=\max\{|X|:X\subseteq V(G),\ G[X]\containsno K_\ell\}.
$$
Thus $\alpha_2(G)$ is the usual independence number. Balogh, Molla and Sharifzadeh~\cite{BMS} settled the triangle-factor problem under the assumption $\alpha_2(G)=o(n)$, and Knierim and Su~\cite{KS} obtained the asymptotically optimal bound for larger cliques. Nenadov and Pehova~\cite{NP} asked for the asymptotically optimal minimum degree condition forcing a $K_r$-factor when $r\mid n$ and $\alpha_\ell(G)=o(n)$. They settled the case $r=\ell+1$.

Fix integers $r>\ell\ge2$ throughout. For $t\ge\ell+1$, let $\RT_\ell(n,K_t,\alpha n)$ be the largest number of edges in an $n$-vertex $K_t$-free graph $G$ with $\alpha_\ell(G)\le\alpha n$. Write
$$
 \rho_\ell(t)=\lim_{\alpha\to0}\limsup_{n\to\infty}
 \frac{\RT_\ell(n,K_t,\alpha n)}{\binom n2}
$$
for the Ramsey--Tur\'an density. We set $\rho_\ell(\ell)=0$ and abbreviate $\rho_\ell(r-1)$ to $\rho$.

Two lower bounds are known for the problem of Nenadov and Pehova. In each construction below, $r\mid n$ and $\alpha_\ell(G)=o(n)$.

\smallskip
\noindent\textbf{Space barrier:}
Following Han, Hu, Wang and Yang~\cite[Proposition~1.9]{HHWY}, take a $K_{\ell+1}$-free graph on a set $X$ of $\ell n/r+1$ vertices with $\ell$-independence number $o(n)$ and add $n-|X|$ universal vertices. Then $\delta(G)\ge(1-\ell/r)n-1$. Each $K_r$ meets $X$ in at most $\ell$ vertices, so $n/r$ disjoint copies cannot cover $X$.

\smallskip
\noindent\textbf{Covering barrier:}
Suppose $\rho>0$. In the construction of Chang, Han, Kim, Wang and Yang~\cite{CHKWY}, a vertex $v$ has a $K_{r-1}$-free neighborhood of order $m=\lfloor n/(2-\rho)\rfloor$ with minimum degree at least $(\rho-o(1))m$ and $\ell$-independence number $o(m)$. The remaining $n-m-1$ vertices form a clique complete to $N(v)$. Thus $v$ lies in no $K_r$, while
$$
 \delta(G)\ge\min\{m,\,n-m-1+(\rho-o(1))m\}
 =\left(\frac{1}{2-\rho}-o(1)\right)n.
$$
When $\rho=0$, the bound $n/2-o(n)$ follows from a divisibility obstruction. Take two disjoint cliques of nearly equal orders, neither divisible by $r$.

Han, Hu, Wang and Yang~\cite[Problem~1.5]{HHWY} asked whether the larger of these two bounds suffices. In view of the constructions above, their question is equivalent to the following conjecture.

\begin{conjecture}\label{conj:main}
For fixed $r>\ell\ge2$, the minimum degree threshold for a $K_r$-factor in $n$-vertex graphs with $r\mid n$ and $\alpha_\ell(G)=o(n)$ is $(D+o(1))n$, where
$$
 D=\max\left\{1-\frac\ell r,\frac1{2-\rho_\ell(r-1)}\right\}.
$$
\end{conjecture}

Chang, Han, Kim, Wang and Yang~\cite{CHKWY} established the threshold for $\ell\ge3r/4$. Han, Hu, Wang and Yang~\cite{HHWY} proved the upper bound for all $r>\ell\ge2$ under stronger restrictions on $\alpha_\ell(G)$, including $\alpha_\ell(G)\le n^c$ for any fixed $0<c<1$. More recently, Chen, Han and Yang~\cite{CHY} settled the case $\ell=r-2$ and singled out $(r,\ell)=(6,3)$ as the next open case.

We prove Conjecture~\ref{conj:main} for all $r>\ell\ge2$. The following theorem gives the upper bound without any restriction on how fast $\alpha_\ell(G)/n$ tends to zero.

\begin{theorem}\label{thm:main}
For every $\mu>0$ there exist $\alpha>0$ and $n_0$ such that every $n$-vertex graph $G$ satisfying
$$
 n\ge n_0,\qquad r\mid n,\qquad
 \alpha_\ell(G)\le\alpha n,\qquad
 \delta(G)\ge(D+\mu)n
$$
has a $K_r$-factor.
\end{theorem}

The two terms in $D$ enter at different stages. Almost-perfect tilings require only the first term.

\begin{theorem}\label{thm:almost}
For every $\nu,\eta>0$ there exist $\alpha>0$ and $n_0$ such that every $n$-vertex graph $G$ with $n\ge n_0$ and
$$
 \delta(G)\ge\left(1-\frac\ell r+\nu\right)n,
 \qquad \alpha_\ell(G)\le\alpha n,
$$
has a $K_r$-tiling leaving at most $\eta n$ vertices uncovered. No divisibility assumption on $n$ is needed.
\end{theorem}

The second term guarantees local reachability and allows us to cover exceptional vertices. We still need to turn local reachability into global closedness so that an absorbing set can handle the vertices left uncovered by Theorem~\ref{thm:almost}.

\begin{lemma}[Absorption]\label{lem:absorbing}
Fix $r>\ell\ge2$ and $\mu,\gamma>0$. There exist $\alpha,\xi>0$ and $n_0$ such that every $n$-vertex graph $G$ with $n\ge n_0$ and
$$
 \delta(G)\ge(D+\mu)n,\qquad \alpha_\ell(G)\le\alpha n
$$
contains a set $A$ with $|A|\le\gamma n$ and $r\mid|A|$ such that $G[A\cup L]$ has a $K_r$-factor for every $L\subseteq V(G)\setminus A$ with $|L|\le\xi n$ and $r\mid|L|$.
\end{lemma}

Liu, Reiher, Sharifzadeh and Staden~\cite[Theorem~1.4]{LRSS} proved $\rho_3(5)=1/6$. Hence Theorem~\ref{thm:main} gives the following immediate consequence.

\begin{corollary}\label{cor:k6}
For every $\mu>0$ there exist $\alpha>0$ and $n_0$ such that every $n$-vertex graph $G$ with $n\ge n_0$, $6\mid n$, $\alpha_3(G)\le\alpha n$, and $\delta(G)\ge(6/11+\mu)n$ has a $K_6$-factor.
\end{corollary}

\begin{proof}
By \cite[Theorem~1.4]{LRSS}, $\rho_3(5)=1/6$. The conclusion follows from Theorem~\ref{thm:main}, since $\max\{1-3/6,1/(2-1/6)\}=6/11$.
\end{proof}

With Theorem~\ref{thm:almost} and Lemma~\ref{lem:absorbing} in hand, we can now prove Theorem~\ref{thm:main}.

\begin{proof}[Proof of Theorem~\ref{thm:main}]
Let $G$ satisfy the hypotheses, with $\alpha$ sufficiently small and $n$ sufficiently large. Apply Lemma~\ref{lem:absorbing} with $\gamma=\min\{1,\mu\}/2$ to set aside an absorbing set $A$, and let $\xi$ be the corresponding absorption constant.

Put $G'=G-A$. Since $|A|\le\gamma n$, we have $|G'|\ge n/2$ and hence $\alpha_\ell(G')\le\alpha n\le 2\alpha|G'|$. Moreover,
$$
 \delta(G')\ge\delta(G)-|A|
 \ge (D+\mu/2)n
 \ge\left(1-\frac\ell r+\frac\mu2\right)|G'|.
$$
Since $\xi$ depends only on $r,\ell,\mu$, we may assume that $2\alpha$ is small enough for Theorem~\ref{thm:almost} with $\nu=\mu/2$ and $\eta=\xi$. We obtain a $K_r$-tiling in $G'$ whose uncovered set $L$ satisfies $|L|\le\xi|G'|\le\xi n$.

Since $|L|\equiv n-|A|\equiv0\pmod r$, the set $A$ can absorb $L$. The graph $G[A\cup L]$ therefore has a $K_r$-factor, which together with the tiling above gives a $K_r$-factor of the whole graph.
\end{proof}

\subsection{Proof strategy}

\noindent\emph{How many vertices should a clique take from each cluster?}
To embed a $K_6$ in a regular pair, one could try to find a triangle in each cluster with all nine edges between them. For pairs of fixed positive density, Han, Hu, Wang and Yang~\cite[Lemma~3.6]{HHWY} achieve this under a stronger bound on $\alpha_3(G)$. With only $\alpha_3(G)=o(n)$, we can find a triangle in any set of linear size. The difficulty is that the three vertices of the first triangle may have too few common neighbors in the other cluster to guarantee a second triangle.

We let the pair densities guide the choice of how many vertices to take. In the reduced graph $R$ on $k$ clusters, the weight $\mathbf{W}_{ij}$ is the density of the pair $ij$ reduced by a small margin and truncated at zero. We process the clusters of a clique in $R$ in a chosen order. Following Balogh, Brada\v{c} and Lidick\'y~\cite[Lemma~4.1]{BBL}, we choose a $K_\ell$ among typical vertices in the current candidate set of cluster $i$. If $b$ of its vertices remain when we consider a later cluster $j$, we can retain $\lceil b\mathbf{W}_{ij}\rceil$ of them with a common neighborhood of linear size in the candidate set of $j$. A \emph{template} records the resulting numbers of vertices taken from the clusters.

For example, suppose $\ell=3$ and three clusters have pairwise weights $2/5$. In the first cluster the rule reduces the number of vertices from $3$ to $2$ and then to $1$. The second cluster contributes $2$ vertices and the last contributes $3$, giving a $K_6$. Cyclically permuting the order gives the templates $(1,2,3)$, $(2,3,1)$ and $(3,1,2)$. Giving each weight $1/6$ uses exactly one unit of capacity in each cluster.

\smallskip
\noindent\emph{Balancing the clusters.}
When the pair weights differ, changing the order can change the size of the clique, so we cannot simply average over permutations. Following Knierim and Su~\cite{KS}, we seek a fractional tiling in the reduced graph. We prove that the same weights that govern the embedding of a single clique suffice to balance the entire tiling. More precisely, the $r$-templates admit a perfect fractional tiling whenever $\delta_w(R)\ge(1-\ell/r)k$ (Proposition~\ref{prop:fractional}).

The link between the embedding rule and this degree condition is \emph{rerooting}. Placing a prescribed cluster $u$ last turns a template $\mathbf{a}$ into one with $\ell$ positions at $u$ and $\lceil\mathbf{a}_i\mathbf{W}_{iu}\rceil$ at each $i\ne u$ (Lemma~\ref{lem:reroot}). Thus we retain at least $(\mathbf{W}\mathbf{a})_u$ positions outside $u$ without increasing the demand on any other cluster.

Suppose a maximum-weight fractional tiling leaves $\tau>0$ units of capacity unused. At any cluster $u$ with spare capacity, every template $\mathbf{a}$ of positive weight satisfies $(\mathbf{W}\mathbf{a})_u\le r-\ell$. Otherwise, after rerooting, we could keep $\ell$ positions at $u$ and $r-\ell+1$ others. Deleting each of the latter in turn gives $r-\ell+1$ new $r$-templates in which each outside position survives exactly $r-\ell$ times. Decreasing the weight of $\mathbf{a}$ by $(r-\ell)\lambda$ and adding weight $\lambda$ for each deletion would use extra capacity only at $u$, increasing the total weight for small $\lambda>0$.

The tiling has weight $(k-\tau)/r$, so the used capacity contributes at most $(r-\ell)(k-\tau)/r$ to the weighted degree of every such $u$. The clusters with spare capacity support no $r$-template, since we could add it to the tiling. A largest template on these clusters therefore has size $q<r$. By rerooting it at each of them and double counting, we find one at which the unused capacity contributes at most $(q-\ell)\tau/q$ (Lemma~\ref{lem:missing-template}). Applying both bounds at this cluster gives
$$
 \delta_w(R)\le\frac{r-\ell}{r}(k-\tau)+\frac{q-\ell}{q}\tau
 <\left(1-\frac\ell r\right)k.
$$
This contradiction proves the fractional tiling result. In Section~\ref{sec:almost} we round the template weights and embed the prescribed cliques to obtain an almost-perfect tiling.

\smallskip
\noindent\emph{Connecting the closed classes.}
When $\delta_w(R)>(1-\ell/r)k$, averaging over a perfect fractional tiling gives, for every $u$, a template $\mathbf{a}$ with $(\mathbf{W}\mathbf{a})_u>r-\ell$. Rerooting now puts $u$ in an $(r+1)$-template. If also $\delta_w(R)>k/2$, we show that every nontrivial partition of the clusters admits a crossing $(r+1)$-template (Proposition~\ref{prop:crossing}). Otherwise a smallest part would contain an $(r+1)$-template, yet a double count using a largest template in that part rules out even an $r$-template.

In Section~\ref{sec:absorption} we apply this to every split of the closed classes into two nonempty groups. We can embed a crossing $K_{r+1}$ even after excluding a small forbidden set. Deleting a vertex on one side or a vertex on the other gives two copies of $K_r$ sharing $r-1$ vertices. Such exchanges across every cut connect all the closed classes and allow us to construct a single absorbing set.

\subsection{Notation}

All graphs are finite and simple, unless they are explicitly weighted. For a graph $G$, we write $|G|$ for $|V(G)|$, $N_G(v)$ for the neighborhood of $v$, $N_G(S)$ for the common neighborhood of a vertex set $S$, and $G[X]$ for the subgraph induced by $X$. For disjoint nonempty sets $A,B$, let $e_G(A,B)$ be the number of edges between them and put $d_G(A,B)=e_G(A,B)/(|A||B|)$. The pair $(A,B)$ is $\varepsilon$-regular in $G$ if $|d_G(X,Y)-d_G(A,B)|\le\varepsilon$ whenever $X\subseteq A$, $Y\subseteq B$, $|X|\ge\varepsilon|A|$ and $|Y|\ge\varepsilon|B|$. We write $G-S$ for the subgraph induced by the remaining vertices, that is, $G-S :=G[V(G)\setminus S]$.  The notation $a\ll b$ means that $a>0$ is chosen sufficiently small in terms of $b$ and the previously fixed parameters.

\section{Preliminaries}\label{sec:weighted}

We use bold lowercase letters for vectors and bold uppercase letters for matrices. Write $\one=(1,\ldots,1)$. Let $k\ge1$ be an integer and let $R$ be a loopless symmetric weighted graph on $[k]=\{1,\ldots,k\}$ with weight matrix $\mathbf{W}$. We denote the entry in row $i$ and column $j$ by $\mathbf{W}_{ij}$. Thus $0\le \mathbf{W}_{ij}\le1$, $\mathbf{W}_{ij}=\mathbf{W}_{ji}$ and $\mathbf{W}_{ii}=0$. Its minimum weighted degree is
$$
 \delta_w(R)=\min_{i\in[k]}(\mathbf{W}\one)_i.
$$
In the positive support graph of $R$, a pair $ij$ is an edge if and only if $\mathbf{W}_{ij}>0$.

\subsection{Regularity and the weighted reduced graph}\label{subsec:weighted-reduced-graph}

\begin{lemma}[Degree form of regularity, {\cite[Lemma~19]{CHM}}]\label{lem:regularity}
For every $\varepsilon>0$ and integers $m_0,p\ge1$, there exist $M$ and $N_0$ with the following property. Given an $N$-vertex graph $H$ with $N\ge N_0$, a partition of $V(H)$ into at most $p$ parts, and $d\in[0,1]$, there exist a partition
$$
 V(H)=V_0\mathbin{\dot\cup}V_1\mathbin{\dot\cup}\cdots
 \mathbin{\dot\cup}V_k
$$
and a spanning subgraph $J\subseteq H$ satisfying the following conditions.
\begin{enumerate}
\item $m_0\le k\le M$, $|V_0|\le\varepsilon N$, and $|V_1|=\cdots=|V_k|=m$.
\item Each $V_i$ with $i\ge1$ lies in a part of the prescribed partition, and $J[V_i]$ is empty.
\item $d_J(v)\ge d_H(v)-(d+\varepsilon)N$ for every $v\in V(H)\setminus V_0$.
\item For distinct $i,j\ge1$, the graph $J[V_i,V_j]$ is empty, or $(V_i,V_j)$ is $\varepsilon$-regular in $J$ with density at least $d$.
\end{enumerate}
\end{lemma}

The cluster bound $M$ may depend on the number $p$ of prescribed parts.
Let $H,J,V_0,V_1,\ldots,V_k$ be as in Lemma~\ref{lem:regularity} with parameters $\varepsilon$ and $d$, and let $\theta>0$. We define the \emph{weighted reduced graph} $R$ on $[k]$, with $i$ representing $V_i$, by
$$
 \mathbf{W}_{ij}=\max\{0,d_J(V_i,V_j)-\theta\}\quad(i\ne j),
 \qquad \mathbf{W}_{ii}=0.
$$
Observe that whenever $\mathbf{W}_{ij}>0$, the pair $(V_i,V_j)$ is $\varepsilon$-regular in $J$ and
$$
 d_J(V_i,V_j)=\mathbf{W}_{ij}+\theta.
$$
The following lemma shows that this construction preserves the minimum degree up to a small error.

\begin{lemma}[Minimum weighted degree]\label{lem:reduced-degree}
The weighted reduced graph $R$ defined above satisfies
$$
 \frac{\delta_w(R)}{k}\ge\frac{\delta(H)}{N}-d-2\varepsilon-\theta.
$$
\end{lemma}

\begin{proof}
Fix $i\in[k]$. Since $J[V_i]$ is empty, counting the edges from $V_i$ to the other nonexceptional clusters gives
$$
 \begin{aligned}
 m^2\sum_{j\ne i}d_J(V_i,V_j)
 &=\sum_{j\ne i}e_J(V_i,V_j)\\
 &=\sum_{v\in V_i}d_J(v)-e_J(V_i,V_0)\\
 &\ge m\bigl(\delta(H)-(d+\varepsilon)N-|V_0|\bigr)\\
 &\ge m\bigl(\delta(H)-(d+2\varepsilon)N\bigr).
 \end{aligned}
$$
Each vertex in $V_i$ loses at most $(d+\varepsilon)N$ neighbors when we pass from $H$ to $J$ and at most another $\varepsilon N$ when we exclude $V_0$. By the definition of the weights and $km\le N$, we obtain
$$
 \begin{aligned}
 \frac{(\mathbf{W}\one)_i}{k}
 &\ge \frac1k\sum_{j\ne i}d_J(V_i,V_j)-\theta\\
 &\ge \frac mN\sum_{j\ne i}d_J(V_i,V_j)-\theta\\
 &\ge \frac{\delta(H)}N-d-2\varepsilon-\theta.
 \end{aligned}
$$
Taking the minimum over $i\in[k]$ proves the claim.
\end{proof}

\subsection{Weighted templates and embedding}

For $\mathbf{a}\in\mathbb Z_{\ge0}^k$, write $\mathbf{a}_i$ for its $i$-th coordinate, $|\mathbf{a}|=\sum_i\mathbf{a}_i$ for its size and $\supp\mathbf{a}=\{i:\mathbf{a}_i>0\}$ for its support.
An \emph{ordered clique} $C$ is a clique in the positive support graph of $R$ equipped with a linear order on its vertices. This order need not agree with the natural order on $[k]$.

\begin{samepage}
\begin{definition}[Sequential template]\label{def:weighted-template}
Let $C$ be an ordered clique. For each $i\in C$, start with $b_i=\ell$ and successively update
$$
 b_i\longleftarrow\lceil b_i\mathbf{W}_{ij}\rceil
$$
as $j$ runs through the vertices following $i$ in order. We say that $C$ \emph{realizes} a~vector~$\mathbf{a}\in\mathbb Z_{\ge0}^k$~if
$$
 \supp\mathbf{a}\subseteq C
 \quad\text{and}\quad
 \mathbf{a}_i\le b_i\quad(i\in C).
$$
A \emph{template} of $R$ is a vector realized by some ordered clique.
\end{definition}
\end{samepage}

We write $\mathcal T_r(R)$ for the family of templates of size $r$. A set $S\subseteq[k]$ \emph{supports} a template $\mathbf{a}$ if $\supp\mathbf{a}\subseteq S$.
If an ordered clique $C$ realizes $\mathbf{a}$, then it also realizes every integer vector $\mathbf{c}$ satisfying $\mathbf{0}\le\mathbf{c}\le\mathbf{a}$. We call this property \emph{downward closure}.

\begin{remark}
In the proof of Lemma~\ref{lem:embedding}, $b_i$ tracks the size of the clique retained in cluster $i$. When processing a later cluster $j$, we retain $\lceil b_i\mathbf{W}_{ij}\rceil$ vertices with a common neighborhood of linear size in the current candidate set of cluster $j$.
We may view a template $\mathbf{a}$ as a multiset of vertices of $R$ in which vertex $i$ has multiplicity $\mathbf{a}_i$. Since each coordinate is at most $\ell$, there are only finitely many templates.
\end{remark}

\begin{lemma}[Embedding in candidate sets]\label{lem:embedding}
For all integers $\ell\ge2$ and $L\ge1$ and all $0<\theta,\zeta\le1$, there exist $\varepsilon_0,\beta>0$ such that the following holds.

Let $R$ be a weighted reduced graph of $G$ as in Section~\ref{subsec:weighted-reduced-graph}, with regularity parameter $\varepsilon\le\varepsilon_0$, density margin $\theta$ and cluster size $m$. Suppose that $\alpha_\ell(G)<\beta m$. For each $i\in[k]$, fix an arbitrary set $X_i\subseteq V_i$ with $|X_i|\ge\zeta m$.

Then for every nonzero template $\mathbf{a}$ of $R$ with $|\supp\mathbf{a}|\le L$, one can select $\mathbf{a}_i$ vertices from each $X_i$ so that the selected vertices form a clique in $G$.
\end{lemma}

\begin{proof}
Set
$$
 c=\frac{\theta}{2^{\ell+1}},\qquad
 \beta=\tfrac12\zeta c^{L-1},\qquad
 \varepsilon_0=\min\{\theta/2,\beta/L\}.
$$
Take an ordered clique realizing $\mathbf{a}$ and delete all vertices of multiplicity zero. This cannot decrease any remaining $b_i$, since each omitted update can only decrease the current value or leave it unchanged, and subsequent updates are monotone. Relabel the remaining vertices $1,\ldots,t$ in order.

\begin{algorithmframe}
\begin{algorithm}[Embedding a template]\label{alg:template-embedding}
\leavevmode\par\nobreak
\textbf{Input.} $G,R,\mathbf{a}$ and $X_1,\ldots,X_t$ as above, together with the spanning subgraph $J$ used to construct $R$.

\textbf{Initialization.} Set $C_j\gets X_j$ for $j=1,\ldots,t$.

\textbf{Iteration.} Process $i=1,\ldots,t$ in order.
\begin{enumerate}
\setlength{\topsep}{2pt}
\setlength{\itemsep}{3pt}
\setlength{\parsep}{0pt}
\setlength{\parskip}{0pt}
\item \textbf{Cleaning.} Delete from $C_i$ every vertex $v$ with $|N_J(v)\cap C_j|<\bigl(d_J(V_i,V_j)-\varepsilon\bigr)|C_j|$ for some $j>i$.
\item \textbf{Choosing a clique.} In $G[C_i]$, choose a copy of $K_\ell$ and denote its vertex set by $K$.
\item \textbf{Trimming.} Process $j=i+1,\ldots,t$ in order. At each step, replace $K$ by a subset of size $\lceil |K|\mathbf{W}_{ij}\rceil$ whose common neighborhood in $J$ contains as many vertices of $C_j$ as possible. Then use the new $K$ to set $C_j\gets C_j\cap N_J(K)$.
\item \textbf{Fixing vertices.} Choose $A_i\subseteq K$ with $|A_i|=\mathbf{a}_i$.
\end{enumerate}
\textbf{Output.} $\bigcup_{i=1}^t A_i$.
\end{algorithm}
\end{algorithmframe}

\smallskip
Consider round $i$ of Algorithm~\ref{alg:template-embedding}. Suppose that for every $j\ge i$ we have $|C_j|\ge 2\beta m$ at the start of the round. We show that we can choose $A_i$ as required while retaining at least a fraction $c$ of each later candidate set in $N_J(A_i)$.

For $j>i$, $\mathbf{W}_{ij}>0$, so $(V_i,V_j)$ in $J$ is $\varepsilon$-regular of density $\mathbf{W}_{ij}+\theta$. As $|C_j|\ge\varepsilon m$, Step~1 deletes at most $\varepsilon m$ vertices from $C_i$ for each such $j$. This leaves
$$
 |C_i|\ge 2\beta m-(t-i)\varepsilon m\ge\beta m>\alpha_\ell(G),
$$
so $G[C_i]$ contains the $K_\ell$ required in Step~2.

To bound the loss in Step~3, fix $j>i$. Just before updating $C_j$, put $b=|K|$ and $s=\lceil b\mathbf{W}_{ij}\rceil$, so $1\le s\le b\le\ell$. The current $K$ lies in the clique from Step~2, and $C_j$ is unchanged since Step~1. Thus $\varepsilon\le\theta/2$ gives $|N_J(v)\cap C_j|\ge(\mathbf{W}_{ij}+\theta/2)|C_j|$ for every $v\in K$. Let $h$ count the vertices of $C_j$ with at least $s$ neighbors in $K$ via edges of $J$. Then
$$
 b(\mathbf{W}_{ij}+\theta/2)|C_j|
 \le e_J(K,C_j)\le (s-1)|C_j|+bh.
$$
Since $s-1<b\mathbf{W}_{ij}$, we have $h\ge(\theta/2)|C_j|$. Each of these $h$ vertices lies in the common neighborhood of some $s$-subset of $K$. There are $\binom bs\le 2^\ell$ such subsets, so
$$
 \max_{\substack{T\subseteq K\\ |T|=s}} |C_j\cap N_J(T)|
 \ge \frac{h}{2^\ell}\ge c|C_j|.
$$
For each $j>i$, Step~3 updates $C_j$ exactly once, attaining this maximum.

The size of $K$ follows the recurrence in Definition~\ref{def:weighted-template} and ends at $b_i\ge\mathbf{a}_i$. Thus in Step~4 we can choose $A_i\subseteq K$ with $|A_i|=\mathbf{a}_i$. Since $K$ only shrinks during the round, for each $j>i$ the clique used to update $C_j$ contains $A_i$. Hence all the retained vertices lie in $N_J(A_i)$.

We now iterate. Initially $|C_j|=|X_j|\ge\zeta m\ge2\beta m$, so we can complete the first round. After $i-1$ rounds, where $2\le i\le t$, each remaining set has been updated once per round, retaining at least a fraction $c$ each time. Since $i\le L$,
$$
 |C_j|\ge c^{i-1}|X_j|\ge\zeta c^{i-1}m\ge\zeta c^{L-1}m=2\beta m
 \qquad(j\ge i).
$$
This allows us to complete round $i$ and hence, by induction, all $t$ rounds.

For $i<j$, $C_j$ lies in $N_J(A_i)$ after round $i$ and can only shrink, so $A_j\subseteq N_J(A_i)$. Each $A_i$ is a clique of size $\mathbf{a}_i$ in $G[X_i]$. Hence $\bigcup_{i=1}^t A_i$ is the required clique.
\end{proof}

\subsection{Rerooting}

Placing a prescribed vertex $u$ last in an ordered clique allows us to give it multiplicity $\ell$. The following lemma specifies the multiplicities we can retain simultaneously at the other vertices.

\begin{lemma}[Rerooting]\label{lem:reroot}
Let $\mathbf{a}$ be a template of $R$ and let $u\in V(R)$. Define the vector $\mathbf{a}'$ by
$$
 \mathbf{a}'_u=\ell,\qquad \mathbf{a}'_i=\lceil \mathbf{a}_i\mathbf{W}_{iu}\rceil\quad(i\ne u)
$$
Then this vector is also a template of $R$, and $\mathbf{a}'_i\le \mathbf{a}_i$ for every $i\ne u$. Moreover,
$$
 |\mathbf{a}'|\ge\ell+(\mathbf{W}\mathbf{a})_u.
$$
\end{lemma}
\begin{proof}
Take an ordered clique realizing $\mathbf{a}$. We first show that we can delete any vertex $j$ without changing the multiplicities of the remaining vertices. Vertices following $j$ are unaffected. For a vertex preceding $j$, say $i$, the computation of $b_i$ simply omits the step $b\leftarrow\lceil b\mathbf{W}_{ij}\rceil$. Since $\lceil b\mathbf{W}_{ij}\rceil\le b$ and each subsequent update is nondecreasing in $b$, omitting this step gives a final value of $b_i$ at least as large as before.

Now, whenever $\mathbf{W}_{iu}=0$, delete vertex $i$ from the clique, preserving the relative order of the remaining vertices. Since $\mathbf{W}_{uu}=0$, the remaining clique does not contain $u$. Each of its vertices is joined to $u$ by an edge of positive weight, so we may append $u$.

For each remaining vertex $i$, we still have $b_i\ge\mathbf{a}_i$ after the deletions. Appending $u$ adds just one more step for $i$, so the new bound on its multiplicity is
$$
 \lceil b_i\mathbf{W}_{iu}\rceil\ge\lceil\mathbf{a}_i\mathbf{W}_{iu}\rceil=\mathbf{a}'_i.
$$
The last vertex $u$ can have multiplicity $\ell$, and every vertex $i$ outside the new clique satisfies $\mathbf{a}'_i=0$. Thus the new ordered clique realizes $\mathbf{a}'$. Since $\mathbf{W}_{iu}\le1$, for every $i\ne u$ we have $\mathbf{a}'_i\le\mathbf{a}_i$. Finally, since $\mathbf{W}$ is symmetric and $\mathbf{W}_{uu}=0$, we have
$$
 |\mathbf{a}'|
 =\ell+\sum_{i\ne u}\lceil\mathbf{a}_i\mathbf{W}_{iu}\rceil
 \ge\ell+\sum_{i\ne u}\mathbf{a}_i\mathbf{W}_{iu}
 =\ell+(\mathbf{W}\mathbf{a})_u.
$$
\end{proof}

\begin{remark}
\begin{enumerate}
\item The vector $\mathbf{W}\mathbf{a}$ records the weighted degree of each vertex into the template $\mathbf{a}$. For each vertex $u$, the coordinate $(\mathbf{W}\mathbf{a})_u$ counts each occurrence of vertex $i$ in $\mathbf{a}$ with weight $\mathbf{W}_{ui}$.
\item To see what rerooting means for the embedding, recall that a template $\mathbf{a}$ prescribes how to embed a clique of order $|\mathbf{a}|$.
Rerooting $\mathbf{a}$ at $u$ gives a new template $\mathbf{a}'$.
Intuitively, in the cluster corresponding to the new root $u$ we choose a $K_\ell$. We take fewer vertices from the other clusters as necessary so that every vertex we retain is adjacent to every vertex of this $K_\ell$.
It is therefore natural to use the weighted degree of the new root $u$ into the original template to estimate how many vertices we can retain.
\end{enumerate}
\end{remark}

\section{Almost-perfect tilings}\label{sec:almost}

\subsection{A Turán-type estimate for weighted templates}\label{subsec:turan}

We use the size of a largest template supported by a vertex set to bound the minimum weighted degree within that set.
\begin{lemma}\label{lem:missing-template}
Let $\mathbf{z}\in\mathbb R_{\ge0}^k$ be nonzero, write $S=\supp \mathbf{z}$ and $\tau=\sum_i \mathbf{z}_i$, and let $t>\ell$ be an integer. If $S$ supports no $t$-template, then there is a vertex $v\in S$ such that
$$
 (\mathbf{W}\mathbf{z})_v\le\left(1-\frac\ell{t-1}\right)\tau.
$$
\end{lemma}
\begin{proof}
Among the templates supported by $S$, choose one of maximum size, say $\mathbf{a}$, and let $q=|\mathbf{a}|$. Such a template exists because every coordinate is at most $\ell$. Taking any vertex of $S$ with multiplicity $\ell$ gives an $\ell$-template, so by downward closure
$$
 \ell\le q\le t-1.
$$
For each $u\in S$, reroot $\mathbf{a}$ at $u$. The resulting template is still supported by $S$. By maximality and Lemma~\ref{lem:reroot},
$$
 \ell+\sum_{i\ne u}\lceil \mathbf{a}_i\mathbf{W}_{iu}\rceil\le q,
 \qquad (\mathbf{W}\mathbf{a})_u\le q-\ell.
$$
Since $\mathbf{W}$ is symmetric,
$$
 \sum_i \mathbf{a}_i(\mathbf{W}\mathbf{z})_i
 =\sum_u \mathbf{z}_u(\mathbf{W}\mathbf{a})_u
 \le(q-\ell)\tau.
$$
Taking the weighted average on the left with weights $\mathbf{a}_i$, we obtain a vertex $v\in\supp \mathbf{a}\subseteq S$ such that
$$
 (\mathbf{W}\mathbf{z})_v\le\left(1-\frac\ell q\right)\tau
 \le\left(1-\frac\ell{t-1}\right)\tau.
$$
\end{proof}

\subsection{Fractional tilings and local exchange}
\begin{definition}\label{def:fractional}
On $R$, a fractional $r$-template tiling is a function $f\colon\mathcal T_r(R)\to\mathbb R_{\ge0}$ satisfying
$$
 \sum_{\mathbf{a}\in\mathcal T_r(R)}\mathbf{a}_i f(\mathbf{a})\le1\qquad(i\in[k]).
$$
If equality holds for every $i$, we call $f$ perfect. The tiling $f$ has weight $\sum_{\mathbf{a}}f(\mathbf{a})$ and support $\supp f=\{\mathbf{a}\in\mathcal T_r(R):f(\mathbf{a})>0\}$.
\end{definition}

We define the coverage vector and the uncovered vector of a tiling $f$ by
$$
 \mathbf{c}=\sum_{\mathbf{a}}f(\mathbf{a})\mathbf{a},\qquad
 \mathbf{z}=\one-\mathbf{c}.
$$
Here $\mathbf{c}_i$ and $\mathbf{z}_i$ are the used and remaining capacities at vertex $i$, respectively.

The zero function is feasible. Summing the capacity constraints shows that every fractional $r$-template tiling has weight at most $k/r$. Since the template family is finite, the feasible region is a nonempty compact subset of a finite-dimensional space. Hence a maximum-weight fractional $r$-template tiling exists.

\begin{lemma}\label{lem:exchange}
Let $f$ be a maximum-weight fractional tiling of $R$ by $r$-templates, and let $\mathbf{c}$ be its coverage vector. If $\mathbf{a}\in\supp f$ and $u\in V(R)$ is a vertex with spare capacity, so that $\mathbf{c}_u<1$, then
$$
 \sum_{i\ne u}\lceil \mathbf{a}_i\mathbf{W}_{iu}\rceil\le r-\ell.
$$
In particular, $(\mathbf{W}\mathbf{a})_u\le r-\ell$.
\end{lemma}

\begin{proof}
Suppose for a contradiction that
$$
\sum_{i\ne u}\lceil \mathbf{a}_i\mathbf{W}_{iu}\rceil\ge r-\ell+1.
$$
By Lemma~\ref{lem:reroot} and downward closure, there is a template of size $r+1$, say $\mathbf{b}$, such that
$$
\mathbf{b}_u=\ell,\qquad \mathbf{b}_i\le \mathbf{a}_i\quad(i\ne u).
$$

Label the positions in $\mathbf{b}$ not occupied by $u$, treating different occurrences of the same vertex as distinct positions. There are $r-\ell+1$ such positions. For each one, delete the corresponding occurrence from a fresh copy of $\mathbf{b}$. By downward closure, this gives $r-\ell+1$ templates of size $r$, counted with multiplicity. Since each labeled position is deleted once, it survives in exactly $r-\ell$ of these templates.

Set
$$
\lambda=\min\left\{
\frac{f(\mathbf{a})}{r-\ell},
\frac{1-\mathbf{c}_u}{\ell(r-\ell+1)}
\right\}>0.
$$
Decrease $f(\mathbf{a})$ by $(r-\ell)\lambda$ and add $\lambda$ to the weight of the template obtained after each deletion, counting repetitions.

For any $j\ne u$, the vertex $j$ occurs in $\mathbf{b}$ exactly $\mathbf{b}_j$ times. Each occurrence survives in exactly $r-\ell$ of the new templates. Thus the additional capacity used at $j$ is
$$
(r-\ell)\mathbf{b}_j\lambda\le (r-\ell)\mathbf{a}_j\lambda,
$$
and reducing the weight of $\mathbf{a}$ frees at least this much capacity at $j$.

On the other hand, $u$ occurs $\ell$ times in each new template, so the additional capacity used at $u$ is
$$
\ell(r-\ell+1)\lambda
\le 1-\mathbf{c}_u,
$$
which is at most the original spare capacity at $u$.

Our choice of $\lambda$ also ensures that $f(\mathbf{a})-(r-\ell)\lambda\ge0$. Thus the adjusted weights still define a fractional $r$-template tiling. Yet its total weight has increased by
$$
(r-\ell+1)\lambda-(r-\ell)\lambda=\lambda>0,
$$
contradicting optimality. Hence
$$
(\mathbf{W}\mathbf{a})_u
=\sum_{i\ne u}\mathbf{a}_i\mathbf{W}_{iu}
\le\sum_{i\ne u}\lceil \mathbf{a}_i\mathbf{W}_{iu}\rceil
\le r-\ell.
$$
\end{proof}

\subsection{Perfect fractional template tilings}\label{subsec:perfect-fractional}

\begin{proposition}\label{prop:fractional}
If $\delta_w(R)\ge(1-\ell/r)k$, then $R$ has a perfect fractional $r$-template tiling.
\end{proposition}

\begin{proof}
Choose a maximum-weight fractional $r$-template tiling $f$ with coverage vector $\mathbf{c}$ and uncovered vector $\mathbf{z}$. Let
$$
 M=\sum_i \mathbf{c}_i=r\sum_{\mathbf{a}}f(\mathbf{a}),\qquad
 \tau=\sum_i \mathbf{z}_i=k-M.
$$
For every $u\in\supp\mathbf{z}$, Lemma~\ref{lem:exchange} gives
$$
 (\mathbf{W}\mathbf{c})_u=\sum_{\mathbf{a}} f(\mathbf{a})(\mathbf{W}\mathbf{a})_u
 \le(r-\ell)\sum_{\mathbf{a}}f(\mathbf{a})
 =\left(1-\frac\ell r\right)M.
$$
Suppose that $\tau>0$. Then $\supp\mathbf{z}$ supports no $r$-template. Otherwise, for any such template $\mathbf{a}$, we could increase its weight $f(\mathbf{a})$ by a sufficiently small positive amount. Apply Lemma~\ref{lem:missing-template} with $t=r$ to obtain a vertex $v\in\supp \mathbf{z}$. Adding the bounds on the two contributions to its weighted degree gives
$$
 \begin{aligned}
 \delta_w(R)&\le(\mathbf{W}\one)_v=(\mathbf{W}\mathbf{c})_v+(\mathbf{W}\mathbf{z})_v\\
 &\le\left(1-\frac\ell r\right)M
       +\left(1-\frac\ell{r-1}\right)\tau\\
 &=\left(1-\frac\ell r\right)k
       -\frac\ell{r(r-1)}\tau
 <\left(1-\frac\ell r\right)k,
 \end{aligned}
$$
which is impossible. Thus $\tau=0$ and the tiling is perfect.
\end{proof}

\subsection{Proof of Theorem~\ref{thm:almost}}

We now connect the weighted reduced graph to the host graph via Szemer\'edi's regularity lemma and prove Theorem~\ref{thm:almost}.

\begin{proof}
We may assume $0<\nu,\eta<1$. Choose $\zeta>0$ small compared with $\eta$, then choose $\theta>0$ small compared with $\nu$. For the embedding step below, let $\varepsilon_0$ and $\beta$ be the constants given by Lemma~\ref{lem:embedding} for $L=r$, density margin $\theta$ and candidate proportion $\zeta$.

Choose $0<\varepsilon\le\varepsilon_0$ so small that
$$
 2\theta+2\varepsilon<\nu,
 \qquad \varepsilon+\zeta<\eta/2.
$$
Let $M$ and $N_0$ be the bounds given by Lemma~\ref{lem:regularity} for this $\varepsilon$, $p=1$ and a fixed sufficiently large $m_0$. Choose $0<\alpha<\beta/(2M)$ and take $n_0\ge N_0$ sufficiently large for the estimates below.

Let $G$ satisfy the hypotheses of Theorem~\ref{thm:almost}. Apply Lemma~\ref{lem:regularity} to $G$ with the trivial initial partition and density cutoff $d=\theta$. Since $m\ge n/(2M)$, the hypothesis $\alpha_\ell(G)\le\alpha n$ implies $\alpha_\ell(G)<\beta m$.

Form the weighted reduced graph $R$ with density margin $\theta$. Since $d=\theta$ and $2\theta+2\varepsilon<\nu$, Lemma~\ref{lem:reduced-degree} gives
$$
 \delta_w(R)\ge\left(1-\frac\ell r\right)k.
$$
By Proposition~\ref{prop:fractional}, $R$ has a perfect fractional $r$-template tiling $f$. Among all such tilings, choose $f$ with $|\supp f|$ as small as possible. If the template vectors in $\supp f$ were linearly dependent, we could vary their weights along a linear dependence until the first weight reached zero. Each equality $\sum_{\mathbf{a}}\mathbf{a}_i f(\mathbf{a})=1$ would still hold, giving a perfect fractional tiling with smaller support. These vectors are therefore linearly independent, so $|\supp f|\le k$.

For each $\mathbf{a}\in\supp f$, we plan to embed
$$
 \left\lfloor(1-\zeta)m f(\mathbf{a})\right\rfloor
$$
copies. The total number of prescribed vertices in any cluster $V_i$ is at most
$$
 \sum_{\mathbf{a}}\mathbf{a}_i(1-\zeta)m f(\mathbf{a})=(1-\zeta)m.
$$
Embed the prescribed copies one at a time using Lemma~\ref{lem:embedding}, with $X_i$ equal to the currently unused vertices of $V_i$. Throughout the process each cluster has at least $\zeta m$ unused vertices. Each $r$-template has support of size at most $r$, so the same embedding constants apply at every step. Only the final $r$ vertices of an embedded copy are removed. Vertices temporarily chosen and then discarded during the embedding remain available.

Since $r\sum_{\mathbf{a}}f(\mathbf{a})=k$ and $|\supp f|\le k$, the total number of uncovered vertices is at most
$$
 |V_0|+\zeta km+rk
 \le(\varepsilon+\zeta)n+rM
 \le\eta n
$$
for sufficiently large $n$. This proves the theorem.
\end{proof}

\section{Absorption}\label{sec:absorption}

We now combine local reachability with Proposition~\ref{prop:crossing} to build a global absorbing set and prove Lemma~\ref{lem:absorbing}. A crossing $(r+1)$-clique permits a single vertex to be exchanged between two parts. Indeed, choose two vertices of the clique in different parts. Deleting either of them leaves a copy of $K_r$. Chaining these exchanges along a spanning tree upgrades local closedness to global closedness.

\subsection{Crossing templates}\label{subsec:crossing}

\begin{corollary}\label{cor:template-through-vertex}
If $\delta_w(R)>(1-\ell/r)k$, then for each $u\in V(R)$, the vertex $u$ belongs to some $(r+1)$-template.
\end{corollary}

\begin{proof}
By Proposition~\ref{prop:fractional}, there is a perfect fractional $r$-template tiling $f$. Since it is perfect, $r\sum_{\mathbf{a}}f(\mathbf{a})=k$. Thus
$$
 \sum_{\mathbf{a}}f(\mathbf{a})(\mathbf{W}\mathbf{a})_u
 =(\mathbf{W}\one)_u\ge\delta_w(R)
 >\left(1-\frac\ell r\right)k
 =(r-\ell)\sum_{\mathbf{a}}f(\mathbf{a}).
$$
Hence there is an $r$-template $\mathbf{a}\in\supp f$ with $(\mathbf{W}\mathbf{a})_u>r-\ell$. By Lemma~\ref{lem:reroot}, rerooting $\mathbf{a}$ at $u$ gives a template $\mathbf{a}'$ with $\mathbf{a}'_u=\ell$. By the symmetry of $\mathbf{W}$,
$$
 \sum_{i\ne u}\mathbf{a}'_i
 =\sum_{i\ne u}\lceil\mathbf{a}_i\mathbf{W}_{iu}\rceil
 \ge(\mathbf{W}\mathbf{a})_u>r-\ell.
$$
The left-hand side is an integer, so it is at least $r-\ell+1$. In $\mathbf{a}'$, keep all positions occupied by $u$, of which there are $\ell$, and choose any $r-\ell+1$ of the remaining positions. Downward closure gives the desired template.
\end{proof}

To construct the absorbing set, we also need a crossing $(r+1)$-template. For this we assume in addition that $\delta_w(R)>k/2$.

\begin{proposition}\label{prop:crossing}
Suppose that
$$
 \delta_w(R)>\max\left\{\frac12,1-\frac\ell r\right\}k.
$$
For every partition of $[k]$ into at least two nonempty classes, $R$ has a template of size $r+1$ whose support meets at least two classes.
\end{proposition}

\begin{proof}
Fix a nontrivial partition of $[k]$ and suppose for a contradiction that $R$ has no crossing $(r+1)$-template. Choose a smallest class $B$ of the partition. Then $|B|\le k/2$.

\begin{claim}\label{clm:small-class-no-r-template}
$B$ supports no $r$-template.
\end{claim}
\begin{proof}
Suppose that $B$ supports an $r$-template. Among all templates supported by $B$, choose one of maximum size, say $\mathbf{b}$, and let $q=|\mathbf{b}|$. Then $q\ge r$.
We estimate $\mathbf 1^{T} \mathbf{W} \mathbf{b}$ by double counting. First, we have
$$
\mathbf 1^{T} \mathbf{W} \mathbf{b}=\sum_{i}\mathbf{b}_i (\mathbf{W} \mathbf 1)_i \ge \delta_w(R) \sum_{i}\mathbf{b}_i = q\delta_w(R).
$$
By Lemma~\ref{lem:reroot}, rerooting $\mathbf{b}$ at any $v\in V(R)$ gives a template of size at least $\ell+(\mathbf{W}\mathbf{b})_v$.
\begin{list}{\labelitemi}{%
    \setlength{\leftmargin}{2em}%
    \setlength{\labelwidth}{1.5em}%
    \setlength{\labelsep}{0.5em}%
    \setlength{\topsep}{2pt}%
    \setlength{\partopsep}{0pt}%
    \setlength{\itemsep}{2pt}%
    \setlength{\parsep}{0pt}}
    \item If $v\in B$, then $(\mathbf{W}\mathbf{b})_v\le q-\ell$. The support of the resulting template is still contained in $B$, so the maximality of $\mathbf{b}$ gives $\ell+(\mathbf{W}\mathbf{b})_v\le q$.
    \item If $v\notin B$, then $(\mathbf{W}\mathbf{b})_v\le r-\ell$. Otherwise the resulting template has size at least $r+1$. Since $\supp\mathbf{b}\subseteq B$, $v$ occupies $\ell$ positions and all other positions come from $B$. Choose any $r-\ell+1$ of the latter and retain every occurrence of $v$. Together with these $\ell$ occurrences, the chosen positions form a crossing $(r+1)$-template by downward closure, a contradiction.
\end{list}
Thus
$$
 \begin{aligned}
\mathbf 1^{T} \mathbf{W} \mathbf{b}
&=\sum_{v\in V(R)}(\mathbf{W}\mathbf{b})_v\\
 &\le(q-\ell)|B|+(r-\ell)(k-|B|)\\
 &=(q-r)|B|+(r-\ell)k\\
 &<(q-r)\delta_w(R)+r\delta_w(R)=q\delta_w(R),
 \end{aligned}
$$
where the last inequality follows from $q\ge r$, $|B|\le k/2<\delta_w(R)$ and $(r-\ell)k<r\delta_w(R)$. This is a contradiction.
\end{proof}

Choose any $u\in B$. By Corollary~\ref{cor:template-through-vertex}, $u$ belongs to an $(r+1)$-template. This template cannot be crossing, so its support is contained in $B$. After we delete any one position, downward closure shows that $B$ supports the resulting $r$-template, contradicting Claim~\ref{clm:small-class-no-r-template}.
\end{proof}
\begin{remark}
      The two lower bounds in the hypothesis fit this calculation exactly.
\end{remark}

\subsection{Local reachability and closed partitions}

\begin{definition}[Connectors and closed sets]\label{def:closed}
Let $H$ be a graph on $N$ vertices. A connector for distinct vertices $u,v\in V(H)$ is a set $T\subseteq V(H)\setminus\{u,v\}$ such that both $H[T\cup\{u\}]$ and $H[T\cup\{v\}]$ have $K_r$-factors. Given $\beta>0$ and an integer $t\ge1$, we say that $u,v$ are $(\beta,t)$-reachable in $H$ if, for every $F\subseteq V(H)\setminus\{u,v\}$ with $|F|\le\beta N$, there is such a connector $T$ disjoint from $F$ with $|T|\le rt-1$. A set $P\subseteq V(H)$ is $(\beta,t)$-closed in $H$ if every pair of distinct vertices in $P$ is $(\beta,t)$-reachable in $H$.
\end{definition}

Connectors for vertices in $P$ may use vertices outside $P$, but all their vertices lie in the specified ambient graph $H$. In particular, closedness in $G[U]$ guarantees that all connectors avoid $V(G)\setminus U$.

We first record two local results of Chang, Han, Kim, Wang and Yang~\cite{CHKWY} together with the closed-partition lemma of Han, Morris, Wang and Yang~\cite{HMWY}.

\begin{lemma}[Local reachability, \cite{CHKWY}]\label{lem:local-reachability}
Fix $r>\ell\ge2$ and $0<\tau<\mu$. There exist $\alpha,\beta_1,\gamma_1>0$ and $n_0$ such that the following holds for every $n\ge n_0$. If an $n$-vertex graph $G$ satisfies
$$
 \delta(G)\ge\left(\frac1{2-\rho}+\mu\right)n,
 \qquad \alpha_\ell(G)\le\alpha n,
$$
then there is a partition $V(G)=B_0\mathbin{\dot\cup}U$ with $|B_0|\le\tau n$ such that every vertex of $U$ is $(\beta_1,1)$-reachable in $G[U]$ to at least $\gamma_1|U|$ other vertices of $U$.
\end{lemma}

\begin{proof}
By \cite[Proposition~1.4]{CHKWY}, the minimum-degree Ramsey--Tur\'an density used there equals $\rho_\ell(r-1)$. Lemma~4.3 of \cite{CHKWY} supplies linearly many pairwise disjoint connectors in $G[U]$ for each relevant pair. Decreasing the constant ensures that a forbidden set of size at most $\beta_1|U|$ cannot intersect all of them, yielding the stated forbidden-set form. The restrictions on $\ell/r$ in the main theorem of \cite{CHKWY} are not hypotheses of this local lemma, so the result holds for every $r>\ell\ge2$.
\end{proof}

\begin{lemma}[Covering a prescribed vertex, \cite{CHKWY}]\label{lem:root-cover}
Fix $r>\ell\ge2$ and $\mu>0$. There exist $\alpha>0$ and $n_0$ such that, whenever $n\ge n_0$ and
$$
 \delta(G)\ge\left(\frac1{2-\rho}+\mu\right)n,
 \qquad \alpha_\ell(G)\le\alpha n,
$$
every vertex $v\in V(G)\setminus F$ lies in a copy of $K_r$ in $G-F$, for every $F\subseteq V(G)$ with $|F|\le\mu n/2$.
\end{lemma}

\begin{proof}
This is \cite[Proposition~1.6]{CHKWY}, using the density equivalence in \cite[Proposition~1.4]{CHKWY}. In the boundary case $r=\ell+1$, the assertion also follows directly by finding a $K_\ell$ in $N_G(v)\setminus F$.
\end{proof}

\begin{lemma}[Closed partition, {\cite[Lemma~4.1, arXiv version]{HMWY}}]\label{lem:closed-partition}
For every $r\ge3$ and $\eta>0$, there exist $\beta_0>0$, an integer $t_0\ge1$ and $N_0$ with the following property. Let $H$ be a graph on $N\ge N_0$ vertices in which every vertex is $(\eta,1)$-reachable to at least $\eta N$ other vertices. Then $V(H)$ has a partition $U_1,\ldots,U_p$ such that
$$
 p\le\lceil1/\eta\rceil,\qquad |U_i|\ge\eta N/2,
$$
and every $U_i$ is $(\beta_0,t_0)$-closed in $H$.
\end{lemma}

\subsection{From local to global closedness}

\begin{lemma}[Global closedness]\label{lem:global-closure}
Fix $r>\ell\ge2$, $\mu>0$ and $0<\tau<\min\{\mu,1/2\}$. There exist $\alpha,\beta>0$, an integer $t\ge1$ and $n_0$ such that every $n$-vertex graph $G$, where $n\ge n_0$, satisfying
$$
 \delta(G)\ge(D+\mu)n,\qquad \alpha_\ell(G)\le\alpha n
$$
has a partition $V(G)=B_0\mathbin{\dot\cup}U$ with $|B_0|\le\tau n$ such that $U$ is $(\beta,t)$-closed in $G[U]$.
\end{lemma}

\begin{proof}
\textbf{Boundary case $r=\ell+1$.} Here $D=1/2$, so for any distinct $u,v\in V(G)$ we have $|N_G(u)\cap N_G(v)|\ge2\mu n$. Choose $\beta<\mu$ and $\alpha<\mu$. After deleting a forbidden set of size at most $\beta n$, the common neighborhood still contains a $K_\ell$, whose vertex set is a connector for $u,v$. Thus we may take $U=V(G)$, $B_0=\varnothing$ and $t=1$.

\smallskip
\noindent\textbf{Local partition and regularity for $r\ge\ell+2$.} Assume now that $r\ge\ell+2$. Decreasing $\tau$ if necessary, we may assume $\tau$ is sufficiently small compared with $\mu$. Apply Lemma~\ref{lem:local-reachability}, and write $H=G[U]$ and $N=|U|$. The constants supplied by that lemma are fixed before any further restriction on $\alpha$. Since $|B_0|\le\tau n$, we have $N\ge n/2$ and
$$
 \delta(H)\ge(D+\mu/2)N.
$$
Set $\eta=\min\{\beta_1,\gamma_1\}$. Lemma~\ref{lem:closed-partition} gives a partition $U_1,\ldots,U_p$ of $U$, with $p\le\lceil1/\eta\rceil$, whose classes have size at least $\eta N/2$ and are $(\beta_0,t_0)$-closed in $H$.

Choose a positive density margin $\theta$ small compared with $\mu$. Apply Lemma~\ref{lem:regularity} to $H$ with density cutoff $d=\theta$ and prescribed partition $U_1,\ldots,U_p$, obtaining $V(H)=V_0\mathbin{\dot\cup}V_1\mathbin{\dot\cup}\cdots\mathbin{\dot\cup}V_k$ and a spanning subgraph $J\subseteq H$. Form the weighted reduced graph $R$ on $[k]$ with density margin $\theta$. For sufficiently small $\varepsilon$, Lemma~\ref{lem:reduced-degree} gives
$$
 \delta_w(R)\ge\left(\frac{\delta(H)}N-2\theta-2\varepsilon\right)k
 >\max\left\{\frac12,1-\frac\ell r\right\}k.
$$
The exceptional set $V_0$ is smaller than every $U_i$, so each class contains at least one nonexceptional cluster. The clusters inherit their class labels and thereby induce a partition of $V(R)$. The exceptional vertices remain in their original closed classes. Closedness in $H$ supplies their connectors.

\smallskip
\noindent\textbf{Connecting the closed classes.} Define a graph $\Gamma$ on $[p]$ by joining $i$ and $j$ if some $(r+1)$-template in $R$ uses clusters from both $U_i$ and $U_j$. Every nontrivial bipartition of $[p]$ induces a bipartition of the clusters. By Proposition~\ref{prop:crossing}, some template meets both sides, so $\Gamma$ has an edge across every such cut. Thus $\Gamma$ is connected. Fix a spanning tree of $\Gamma$.

We now show how to connect any two distinct vertices $u,v\in U$ while avoiding a set $F\subseteq U\setminus\{u,v\}$ of size at most $\beta N$, where $\beta>0$ will be chosen sufficiently small. Vertices in the same class can be connected using that class's closedness. Otherwise, let $i_0,\ldots,i_q$ be the tree path between their classes, so that
$$
 u\in U_{i_0},\qquad v\in U_{i_q},\qquad q\le p-1.
$$
For each path edge, apply Lemma~\ref{lem:embedding} with host graph $H$ and retained subgraph $J$ to realize a corresponding crossing template as an $(r+1)$-clique. In $H$, choose the vertex sets of these cliques $Q_1,\ldots,Q_q$ successively, pairwise disjoint and avoiding $F\cup\{u,v\}$. Pick
$$
 x_a\in Q_a\cap U_{i_{a-1}},\qquad
 y_a\in Q_a\cap U_{i_a}\qquad(1\le a\le q).
$$
Use the original closed classes to choose pairwise disjoint connectors $T_0,\ldots,T_q$ for
$$
 (u,x_1),\quad (y_1,x_2),\quad\ldots,\quad
 (y_{q-1},x_q),\quad (y_q,v),
$$
respectively, requiring every connector to avoid $F$, $u,v$, all the $Q_a$ and the previously chosen connectors (omitting its own two endpoints from the forbidden set). Put
$$
 T=\bigcup_{a=1}^q Q_a\ \cup\ \bigcup_{a=0}^q T_a.
$$
The two required $K_r$-factors are given explicitly by the following partitions into disjoint blocks.
$$
 \begin{array}{ll}
 T\cup\{u\}:&T_0\cup\{u\},\quad Q_a\setminus\{y_a\},\quad T_a\cup\{y_a\}\quad(1\le a\le q),\\[3pt]
 T\cup\{v\}:&T_q\cup\{v\},\quad Q_a\setminus\{x_a\},\quad T_{a-1}\cup\{x_a\}\quad(1\le a\le q).
 \end{array}
$$
Each block has a $K_r$-factor, and
$$
 |T|\le q(r+1)+(q+1)(rt_0-1)
 =r\bigl((q+1)t_0+q\bigr)-1.
$$
Hence we may take $t=\lceil1/\eta\rceil(t_0+1)-1$, uniformly over all possible partitions.

\smallskip
\noindent\textbf{Parameter hierarchy.} To verify that no circular dependencies arise, fix first the local reachability constants $\beta_1,\gamma_1$ and then $\eta,\beta_0,t_0$. Choose $\theta$, and apply Lemma~\ref{lem:embedding} with $L=r+1$ and candidate proportion $1/2$. Choose $\varepsilon$ small enough for that lemma and for the preceding degree and class-size bounds. Lemma~\ref{lem:regularity} then outputs a fixed cluster bound $M$, so each cluster has size at least $N/(2M)\ge n/(4M)$. Finally, decrease $\alpha$ to meet the embedding lemma's independence condition in a cluster, and set
$$
 \beta\le\min\{\beta_0/4,1/(8M)\}.
$$
A forbidden set of size at most $\beta N$ removes at most a quarter of any cluster, and all additional excluded vertices form a set of bounded size depending only on $r,p,t_0$. For large $n$, each candidate set still contains at least $|V_i|/2$ vertices of its cluster $V_i$, and the total forbidden set passed to each class has size at most $\beta_0N$. Decreasing $\alpha$ preserves all earlier applications.
\end{proof}

\subsection{Proof of Lemma~\ref{lem:absorbing}}

\begin{lemma}[Absorbing-set extraction]\label{lem:absorber-extraction}
Fix $r\ge3$, an integer $s\ge1$ and $\kappa>0$. There exist $\xi>0$ and $N_0$ such that the following holds. Suppose that $H$ is an $N$-vertex graph, $N\ge N_0$, and that for every $S\in\binom{V(H)}r$ there are at least $\kappa N$ pairwise disjoint sets $A_S\subseteq V(H)\setminus S$, each of size at most $rs$, for which both $H[A_S]$ and $H[A_S\cup S]$ have $K_r$-factors. Then there is a set $A\subseteq V(H)$ with
$$
 |A|\le2\kappa N,\qquad r\mid |A|,
$$
such that $H[A\cup L]$ has a $K_r$-factor for every $L\subseteq V(H)\setminus A$ with $|L|\le\xi N$ and $r\mid |L|$.
\end{lemma}

\begin{proof}
Apply the absorbing-set lemma of Nenadov and Pehova in the bounded-size form of \cite[Lemma~4.1 and Definition~2.1]{HHWY} with input constant $\min\{\kappa,1/4\}$. It gives a set $A_0$ of size at most $\min\{\kappa,1/4\}N$ and a constant $\xi_0>0$. The conclusion of the lemma applies whenever $|L|\le\xi_0N$ and $r\mid(|A_0|+|L|)$. Choose $P\subseteq V(H)\setminus A_0$ with $|P|\le r-1$ and $r\mid(|A_0|+|P|)$, and put $A=A_0\cup P$. For sufficiently large $N$, we have $|A|\le2\kappa N$ and $|P|\le\xi_0N/2$. Applying the original conclusion to $P\cup L$ proves the assertion with $\xi=\xi_0/2$.
\end{proof}

\begin{proof}[Proof of Lemma~\ref{lem:absorbing}]
We may assume $\gamma<\mu/4$. Apply Lemma~\ref{lem:global-closure} with $0<\tau<\min\{\mu,\gamma/(4r),1/2\}$. This gives $V(G)=B_0\mathbin{\dot\cup}U$, where $|B_0|\le\tau n$ and $U$ is $(\beta,t)$-closed in $H=G[U]$. Put $N=|U|\ge n/2$.

We first construct small absorbers inside $U$. Fix $S=\{s_1,\ldots,s_r\}\subseteq U$ and a forbidden set $F\subseteq U\setminus S$ of size at most $\beta N/2$. Choose two vertices in $U\setminus(F\cup S)$, find a connector avoiding $F\cup S$, and take one clique from the factor on that connector together with its first endpoint. Denote the vertices of this clique by $v_1,\ldots,v_r$. For each $i$, choose a connector $T_i$ for $s_i,v_i$ successively so that the connectors are pairwise disjoint and avoid $F$, $S$, and $\{v_1,\ldots,v_r\}$ (omitting their own endpoints at each step). Only a bounded number of additional vertices is excluded, so closedness applies for large $N$. The set
$$
 A_S=\{v_1,\ldots,v_r\}\cup\bigcup_{i=1}^r T_i,
 \qquad |A_S|\le r^2t,
$$
is an absorber for $S$. Indeed, $A_S$ is tiled by the factors on $T_i\cup\{v_i\}$, while $A_S\cup S$ is tiled by $\{v_1,\ldots,v_r\}$ and the factors on $T_i\cup\{s_i\}$.

Since the construction avoids every forbidden set of size at most $\beta N/2$, greedy repetition gives at least $\kappa N$ pairwise disjoint absorbers for each $S$, where we fix any sufficiently small
$$
 0<\kappa<\min\{\beta/(8r^2t),\gamma/8\}.
$$
Apply Lemma~\ref{lem:absorber-extraction} to $H$ with $s=rt$ to obtain $A_1\subseteq U$ and $\xi_1>0$ such that $r\mid|A_1|$, $|A_1|\le2\kappa N\le\gamma n/4$, and $A_1$ absorbs every set of at most $\xi_1N$ vertices outside $A_1$ in $U$ whose size is divisible by $r$.

It remains to cover $B_0$. Use Lemma~\ref{lem:root-cover} to choose pairwise disjoint copies of $K_r$, one through each vertex of $B_0$, avoiding $A_1$, all other uncovered vertices of $B_0$, and all cliques already chosen. Throughout this process the forbidden set has size at most
$$
 |A_1|+r|B_0|\le\gamma n/2<\mu n/2.
$$
Decrease $\alpha$ if necessary to meet the hypothesis of Lemma~\ref{lem:root-cover}. Let $K$ be the union of the vertex sets of the chosen cliques and put $A=A_1\cup K$. Then $B_0\subseteq A$, $r\mid|A|$ and $|A|\le\gamma n$.

Finally set $\xi=\xi_1/2$. Every admissible $L\subseteq V(G)\setminus A$ lies in $U\setminus A_1$ and satisfies $|L|\le\xi n\le\xi_1N$. Thus $A_1$ absorbs $L$, and the cliques on $K$ complete the $K_r$-factor on $A\cup L$. We choose $\gamma,\tau$ before the closedness constants and $\kappa$ before $\xi_1$. Finally, we take the minimum of the independence constants required above.
\end{proof}

\noindent\textbf{AI statement.} We used generative AI tools, primarily OpenAI Codex, to develop the mathematical arguments, explore alternative proofs, check intermediate steps, and draft and revise the manuscript.  The authors have reviewed and verified all proofs, arguments, and take full responsibility for the content of this article.

\end{document}